\documentclass[11pt,a4paper]{article}

\usepackage{amsmath,amssymb,amsthm,mathtools}
\usepackage{geometry}
\usepackage{microtype}
\usepackage{booktabs}
\usepackage[numbers,sort&compress]{natbib}
\usepackage[hidelinks]{hyperref}
\newtheorem{theorem}{Theorem}[section]
\newtheorem{proposition}{Proposition}
\newtheorem{lemma}{Lemma}[section]
\newtheorem{corollary}{Corollary}
\newtheorem*{conjecture}{Conjecture}

\newcommand{\Z}{\mathbb Z}
\newcommand{\N}{\mathbb N}
\newcommand{\E}{\mathbb E}
\newcommand{\one}{\mathbf 1}
\newcommand{\dens}{\operatorname{dens}}
\newcommand{\U}{\mathcal U}
\newcommand{\PP}{\mathcal P}
\newcommand{\D}{\mathcal D}

\title{On admissible tuples and prime gaps}
\hypersetup{
  pdftitle={On admissible tuples and prime gaps},
  pdfauthor={Huixi Li and Chaohang Ma}}
\author{Huixi Li\thanks{School of Mathematical Sciences and LPMC,
Nankai University, Tianjin 300071, People's Republic of China.
\textit{Email address}\quad
\mbox{\href{mailto:lihuixi@nankai.edu.cn}{lihuixi@nankai.edu.cn}}.}
\and
Chaohang Ma\thanks{School of Mathematical Sciences and LPMC,
Nankai University, Tianjin 300071, People's Republic of China.
\textit{Email address}\quad
\mbox{\href{mailto:ma.chaohang.math@gmail.com}{ma.chaohang.math@gmail.com}}.}}
\date{}
\DeclareFontFamilySubstitution{TS1}{cmr}{lmr}
\begin{document}

\maketitle
\vspace{-1.6em}

\begin{abstract}
Let \(D\) be a set of positive integers containing a difference from
every admissible \(k\)-tuple. For every integer \(k\ge2\), we prove
that the least possible lower Banach density of \(D\) is \(1/Q(k)\),
where \(Q(k)\) is the largest positive integer \(q\) with \(\varphi(q)<k\).
This determines the binary extremal density of Granville, Kane,
Koukoulopoulos and Lemke Oliver. For each fixed \(1\le\beta<6/5\)
and all sufficiently large \(k\), every such set of lower Banach
density at most \(\beta/Q(k)\) contains all positive multiples of
a unique \(q\) with \(\varphi(q)<k\). The factor \(6/5\) is sharp.
We also prove that the gaps occurring infinitely often between
consecutive primes form a set of lower Banach density at least \(1/6\).
\end{abstract}


\section{Introduction}

A finite set of integers is \emph{admissible} if it misses at least one
residue class modulo every prime. It is a \emph{Dickson tuple} if
infinitely many of its translates consist entirely of primes.
Following the work of Y.~Zhang~\cite{Zhang} on bounded gaps between
primes, Maynard~\cite[Sections~1 and~4]{Maynard} and, independently,
Tao~\cite{Tao} proved that for each \(m\) there is a \(k\) such that
every admissible \(k\)-tuple contains a Dickson \(m\)-tuple.
For \(m=2\), Maynard obtained \(k=105\) and
Polymath~\cite[Theorem~16(i)]{Polymath} obtained \(k=50\).

With \(49\) shifts, Stadlmann~\cite[Section~6.2]{Stadlmann} and
H.~Zhang~\cite[Theorem~6.3 and Section~7]{HZ} obtained infinitely many
gaps of size at most \(240\) between consecutive primes. With \(48\)
shifts, Kintali~\cite[Section~7]{Kintali} and
Song and Yue~\cite[Theorem~4.33]{SY48} report the bound \(236\).
For the assertion about \emph{every} admissible \(k\)-tuple with \(m=2\),
Charton et al.~\cite[Section~12]{Charton} and
OpenAI~\cite[Theorem~1.1]{OpenAI} report \(k=45\) and \(k=40\),
respectively. Song and Yue report \(k=38\)~\cite[Theorem~4.1]{SY38}
and, more recently, \(k=35\)~\cite[Theorem~5.97]{SongYue}.

Granville, Kane, Koukoulopoulos and Lemke Oliver~\cite{GKKLO} asked
how large a proportion of all \(m\)-tuples one can prove to be Dickson
tuples from this information alone. For \(m=2\), a pair is a Dickson
tuple precisely when its absolute difference occurs infinitely often
as a difference of primes. How sparse can a set of integers be if it contains a
difference from every admissible \(k\)-tuple?

Write \(\N=\{1,2,\ldots\}\).
A set \(D\subseteq\N\) \emph{meets} a set \(A\subseteq\Z\) if
\(|a-b|\in D\) for some distinct \(a,b\in A\). Let \(\D_k\) consist
of the sets \(D\) meeting every admissible \(k\)-tuple.
Counting ordered pairs in \([-N,N]^2\) by their absolute difference
gives the binary density of Granville et al.~\cite[(1.1)]{GKKLO} in the form
\begin{equation*}
 \delta(2,k)=\inf_{D\in\D_k}d_2(D),\qquad
 d_2(D)=\liminf_{N\to\infty}
 \frac{2}{(2N)^2}\sum_{j=1}^{2N}|D\cap[1,j]|.
\end{equation*}
Granville et al.~\cite[Theorem~1.2 and Section~2]{GKKLO} proved that
\(\delta(2,k)\asymp 1/(k\log\log k)\) as \(k\to\infty\).
For the value \(k=50\) supplied by Polymath they obtained
\begin{equation*}
 \frac1{354}<\delta(2,50)\le\frac1{210}.
\end{equation*}
Ahmad~\cite[(3)]{Ahmad} reports the improved lower bound
\(\delta(2,50)\ge 1/294\).

The upper bound comes from a single modulus. By the Chinese remainder
theorem, any admissible tuple has a translate consisting of integers
coprime to \(210\). Since \(\varphi(210)=48\), two members of any
such \(50\)-tuple lie in the same class modulo \(210\). Thus \(210\N\)
meets every admissible \(50\)-tuple. Could a thinner set do the same?

To test the construction, we determined \(\delta(2,k)\) for \(2\le k\le10\).
\begin{center}
\begin{tabular}{@{}c*{9}{c}@{}}
\toprule
\(k\) & \(2\) & \(3\) & \(4\) & \(5\) & \(6\) & \(7\) & \(8\) & \(9\) & \(10\)\\
\midrule
\(\delta(2,k)\) & \(1/2\) & \(1/6\) & \(1/6\) & \(1/12\) & \(1/12\)
 & \(1/18\) & \(1/18\) & \(1/30\) & \(1/30\)\\
\bottomrule
\end{tabular}
\end{center}
\noindent
The jump from \(1/18\) to \(1/30\) at \(k=9\) reflects the fact
that \(30\) has exactly eight reduced residue classes. More generally,
each denominator in the table is
\begin{equation*}
 Q(k)=\max\{q\in\N:\varphi(q)<k\}.
\end{equation*}
The same translation argument gives \(q\N\in\D_k\) whenever
\(\varphi(q)<k\). Taking \(q=Q(k)\) gives the upper bound \(1/Q(k)\)
implicit in the construction of Granville et al.~\cite[proof of Lemma~3.1]{GKKLO}.
The table suggested that equality always holds.
The distinct values of \(Q(k)\) are the sparsely totient numbers of
Masser and Shiu~\cite{MS}.

We use the lower Banach density and the lower asymptotic density
\begin{equation*}
 d_*(D)=\lim_{N\to\infty}\inf_{u\in\Z_{\ge0}}
          \frac{|D\cap(u,u+N]|}{N},\qquad
 \underline d(D)=\liminf_{N\to\infty}\frac{|D\cap[1,N]|}{N}.
\end{equation*}
We have \(d_*(D)\le\underline d(D)\le d_2(D)\).

\begin{theorem}\label{main}
For every integer \(k\ge2\),
\begin{equation*}
 \min_{D\in\D_k}d_*(D)
 =\min_{D\in\D_k}\underline d(D)
 =\delta(2,k)=\frac1{Q(k)}.
\end{equation*}
\end{theorem}

In particular, \(Q(50)=210\), so \(\delta(2,50)=1/210\). Does every
\(D\in\D_k\) of density close to the minimum contain \emph{all}
positive multiples of some modulus?

\begin{theorem}\label{rigid}
Fix \(1\le\beta<6/5\). For all sufficiently large \(k\) in terms of
\(\beta\), every \(D\in\D_k\) with \(d_*(D)\le\beta/Q(k)\) contains
\(q\N\) for a unique positive integer \(q\) with \(\varphi(q)<k\).
At the endpoint \(\beta=6/5\) the conclusion fails for infinitely many \(k\).
\end{theorem}

List the moduli \(q\) with \(\varphi(q)<k\) in decreasing order
\(Q_1=Q(k)>Q_2>\cdots\). Theorem~\ref{rigid} also determines the
minimum when \(D\) must omit a multiple of each of the first
\(j-1\) moduli.

\begin{corollary}\label{successive}
Fix \(5/6<\alpha<1\). For all sufficiently large \(k\) and every
\(j\) with \(Q_j\ge\alpha Q_1\),
\begin{equation*}
 \min_{\substack{D\in\D_k\\Q_i\N\not\subseteq D\ (i<j)}}d_*(D)
 =\frac1{Q_j}.
\end{equation*}
Every set attaining this minimum contains \(Q_j\N\).
The same conclusions hold for \(\underline d\) and \(d_2\).
\end{corollary}

We turn to differences of primes. Let \(\mathcal K\) be the set of
positive integers \(h\) for which \(p\) and \(p+h\) are both prime
for infinitely many primes \(p\). Let \(\mathcal G\) be the subset for
which the two primes can be taken consecutive infinitely often.
These are the Kronecker numbers and the de Polignac numbers,
respectively.
Hanson~\cite{Hanson} gave a lower density bound for \(\mathcal K\).
Huang and Wu~\cite{HW} proved that \(\mathcal K\) meets every set of
\(721\) integers. Goswami, Huang and Wu~\cite[Appendix]{GHW} used this
to give a lower bound for the proportion of Kronecker numbers among the even integers.
Pintz~\cite{Pintz} proved that \(\mathcal G\) has positive lower
density and bounded gaps. Pan~\cite[Theorem~1.2]{Pan} showed that
\(\mathcal G\) meets every admissible tuple of size at least
\(3.5\cdot10^6\). Goswami~\cite{Goswami} studied the corresponding
question for arbitrary sets of integers.

The best lower bound on \(d_*(\mathcal K)\) that follows from
\(\mathcal K\in\D_{50}\) alone is \(1/210\). Now partition a sufficiently
large admissible tuple of size divisible by \(400\) into four equal parts.
For any such partition, Merikoski's sieve~\cite[Proposition~18]{Merikoski}
gives infinitely many translates with primes in at least two parts.
This yields a stronger bound even for consecutive primes.

\begin{theorem}\label{gaps}
The sets of Kronecker and de Polignac numbers satisfy
\begin{equation*}
 d_*(\mathcal K)\ge d_*(\mathcal G)\ge\frac16.
\end{equation*}
\end{theorem}

For \(2\le m\le k\), following Granville et al.~\cite[(1.1)]{GKKLO}, let \(\delta(m,k)\) be the infimum of
\(\liminf_{N\to\infty}|\mathcal F\cap[-N,N]^m|/(2N)^m\)
over translation- and permutation-invariant families
\(\mathcal F\subseteq\Z^m\) containing an ordered \(m\)-tuple
of distinct elements from every admissible \(k\)-tuple.
Let \(t(k,m)\) be the limiting minimum edge density of an
\(m\)-uniform hypergraph in which every \(k\) vertices contain an
edge, as the number of vertices tends to infinity.

\begin{conjecture}
For each fixed \(m\ge2\), as \(k\to\infty\),
\begin{equation*}
 \delta(m,k)\sim\frac{e^{-(m-1)\gamma}t(k,m)}{(\log\log k)^{m-1}},
\end{equation*}
where \(\gamma\) is Euler's constant.
\end{conjecture}

For \(m=2\) this follows from Theorem~\ref{main},
the estimate for \(Q(k)\) in Lemma~\ref{size} and Tur\'an's
theorem, which gives \(t(k,2)=1/(k-1)\).

\medskip
\noindent\textbf{Methods of proof.}
Granville et al.~\cite[Section~3]{GKKLO} used a moment estimate and the Lov\'asz
local lemma to find an admissible \(k\)-tuple avoiding a sparse set
\(D\). To reach the exact bound, we ask what prevents such a choice
when the density approaches \(1/Q(k)\).

For Theorem~\ref{rigid}, take as vertices the integers coprime to every prime up to \(k\).
Join two vertices if their distance lies in \(D\). Any \(k\) vertices form an admissible
tuple, so every independent set has size at most \(k-1\). Using an invariant mean
attaining \(d_*(D)\), we discard a set of large-degree vertices of negligible mass.
The closed neighbourhoods of a maximum independent set cover the remaining graph.
Vertices covered once form disjoint cliques of total relative mass at least \(2-\beta-o(1)\).

Our new step is to combine the counts of pairs at each distance over the
larger cliques before applying the moment estimate, since a single clique
may be too small. For the symmetric set \(P\) of frequent differences,
\(2-\beta>2\beta/3\) gives \(3P\subseteq P-P\), so \(P-P\) is a subgroup
\(q\Z\). Triple intersections show that the missing multiples of \(q\)
have mass \(o(1/q)\). A single missing multiple \(t\) would let us choose
pairs \(x,x+t\) and exceed the independence bound \(k-1\).
If there were at least \(k\) reduced residue classes modulo \(q\), we could
choose independent representatives from \(k\) of them. Explicit estimates
and a finite verification give the minimum for every \(k\).

For Theorem~\ref{gaps}, we use two residue classes modulo \(6\) in
four intervals. If \(d_*(D)<1/6\), a positive proportion of the
resulting quadruples avoid \(D\). Repeated averaging then gives an
admissible tuple with every difference between parts outside \(D\),
which rules out \(D=\mathcal G\) by Merikoski's sieve.

\section{A general rigidity principle}

We prove the rigidity assertion of Theorem~\ref{rigid} in a more general
setting. Let \(\PP\) be a finite set of primes and let
\(\U=(U_p)_{p\in\PP}\), where \(\varnothing\ne U_p\subseteq\Z/p\Z\).
Write \(d_p=p-|U_p|\) and put
\begin{align*}
 S(\U)&=\{n\in\Z:n\bmod p\in U_p\text{ for every }p\in\PP\},\\
 \Phi(q)&=q\prod_{\substack{p\mid q\\p\in\PP}}
                   \left(1-\frac{d_p}{p}\right),&
 Q_{\U}(k)&=\max\{q\in\N:\Phi(q)<k\}.
\end{align*}
Exactly \(\Phi(q)\) classes modulo \(q\) occur in \(S(\U)\), each
with the same relative density.

\begin{proposition}\label{sieve}
Fix \(1\le\beta<6/5\). There is a constant \(c_\beta>0\) such that
the following holds for all sufficiently large \(k\).
Suppose \(d_p\le c_\beta\log\log k\) for every \(p\in\PP\) and
\(D\subseteq\N\) satisfies \(d_*(D)\le\beta/Q_{\U}(k)\).
Then \(D\) meets every \(k\)-element subset of \(S(\U)\) if and only if
\(q\N\subseteq D\) for some \(q\) with \(\Phi(q)<k\).
Such a \(q\) is unique. The minimum lower Banach density under the
meeting condition is \(1/Q_{\U}(k)\).
\end{proposition}

For the application to Theorem~\ref{rigid} take
\(\PP=\{p:p\le k,\ p\text{ prime}\}\) and let \(U_p\) consist of
the nonzero classes. A \(k\)-tuple is admissible precisely when it
has a translate in \(S(\U)\). Indeed, translate an omitted class
to zero for each \(p\le k\) and combine these translations by the
Chinese remainder theorem. Larger primes impose no condition.
If a prime \(p>k\) divides \(q\), then \(\Phi(q)\ge p\) and
\(\varphi(q)\ge p-1\ge k\). Otherwise \(\Phi(q)=\varphi(q)\).
Thus the two conditions on \(q\) are equivalent, and
\(Q_{\U}(k)=Q(k)\). Since translation preserves differences,
Proposition~\ref{sieve} gives the assertion for \(\beta<6/5\).
We treat the endpoint in Section~5.

\subsection{Invariant means}

A translation-invariant mean \(\mu\) on \(\Z\) is a positive linear
functional on the bounded real functions on \(\Z\) such that
\(\mu(1)=1\) and \(\mu(f(\cdot+h))=\mu(f)\) for every \(h\in\Z\). We write \(\mu(X)=\mu(\one_X)\).
Every such mean is uniform on residue classes and vanishes on finite
sets. In an iterated mean the rightmost mean is taken first.

\begin{lemma}\label{mean}
For every \(D\subseteq\N\) there is an extreme invariant mean \(\mu\) with
\(\mu(\N)=1\), \(\mu(D)=d_*(D)\) and
\begin{equation}\label{product}
 \mu_h\mu_x\one_A(x)\one_C(x+h)=\mu(A)\mu(C)
 \qquad(A,C\subseteq\Z).
\end{equation}
\end{lemma}

\begin{proof}
A weak\(^*\) cluster point of averages on intervals attaining the
minimum counts in \(d_*(D)\) is invariant and has the desired values
on \(\N\) and \(D\). Conversely, for any invariant mean giving \(\N\)
mass one, averaging \(\one_D(x+i)\) over \(1\le i\le N\) first gives
a lower bound for the mean of \(\one_D\) by the minimum proportion
on intervals of length \(N\) in \(\N\). Letting \(N\) tend to infinity, we see that
the two requirements successively specify faces of the weak\(^*\) compact convex set of
invariant means. By the Krein--Milman theorem~\cite{KM} we may choose
\(\mu\) extreme in this set.

For fixed \(A\), the functional \(f\mapsto\mu_h\mu_x\one_A(x)f(x+h)\)
is invariant by translation of \(h\), is positive and is dominated by
\(\mu\) on nonnegative functions. Its mass is \(\mu(A)\). Normalizing
this functional and its difference from \(\mu\) when their masses
are positive gives a convex decomposition of \(\mu\). Extremality
therefore gives \eqref{product}, including the cases of mass zero or one.
\end{proof}

\subsection{Restrictions at large primes}

We now fix \(1\le\beta<6/5\) and begin the proof of Proposition~\ref{sieve}.
It suffices to prove the assertion along every sequence \(k\to\infty\)
with \(d_p\le L\) for all \(p\in\PP\), where \(L\ge1\) is an integer and
\(L=o(\log\log k)\). Otherwise we could choose counterexamples with
\(k_j\to\infty\) and \(d_p\le(\log\log k_j)/j\) for every \(p\in\PP\),
and take \(L_j=\lceil(\log\log k_j)/j\rceil\).
We may discard primes \(p>kL\). At each such prime a set of \(k\)
integers has at most \(kL<p\) forbidden translations. The Chinese
remainder theorem supplies a translation satisfying all the discarded
conditions and preserving the others. Also \(p-d_p\ge k\) at these primes,
so discarding them does not affect the moduli with \(\Phi(q)<k\).

Write \(S=S(\U)\), \(r=k-1\), \(\ell=\log\log k\) and put
\begin{equation*}
 M=\frac{\ell}{1+L},\qquad s=M\log k,\qquad
 B=\prod_{\substack{p\in\PP\\p\le s}}(1-d_p/p)^{-1},\qquad
 \Delta=\frac1{rB}.
\end{equation*}
Let \(T\) be the set of integers satisfying the restrictions at
\(p\in\PP\) with \(p>s\). For a periodic set \(V\), write \(\dens V\)
for the proportion it occupies in a full period. Then
\(\tau=\dens T\) and \(\sigma=\dens S\) satisfy \(\sigma=\tau/B\).
We choose \(s\) large enough that \(k^{1/s}=1+o(1)\), but small enough
that the factors up to \(s\) give the correct size of \(Q_{\U}(k)\).

\begin{lemma}\label{size}
We have \(\log(1/\sigma)=O(\ell^2)\), \(\Delta=k^{-1+o(1)}\) and
\(Q_{\U}(k)=(1+o(1))rB\). In particular, for the nonzero classes
at the primes \(p\le k\), we have \(Q(k)\sim e^\gamma k\log\log k\).
Uniformly for \(q\le k^C\) with \(C\) fixed,
\begin{equation}\label{tailq}
 \prod_{\substack{p\in\PP,\ p>s\\p\mid q}}(1-d_p/p)^{-1}=1+o(1).
\end{equation}
\end{lemma}

\begin{proof}
For \(p\le2L+4\) use \(|U_p|\ge1\). For larger primes the logarithm
of each reciprocal factor is at most \(2L/p\). Summing up to \(kL\)
gives \(\log(1/\sigma)\ll L\log(2L)+L\ell\), which also bounds
\(\log B\). The logarithm of the product in \eqref{tailq} is
\(O(L\log q/(s\log s))=o(1)\). Since \(\Phi(q)\ge q\sigma\),
any \(q\) with \(\Phi(q)\le r\) is at most \(k^{1+o(1)}\), and hence
at most \((1+o(1))rB\) by \eqref{tailq}.

For the reverse bound put \(v=(\log k)/M\) and
\(R=\prod_{p\in\PP,\,p\le v}p\). We have \(R=k^{o(1)}\) by the
prime number theorem. Summing over dyadic intervals gives
\begin{equation*}
 \sum_{\substack{p\in\PP\\v<p\le s}}\frac{d_p}p
 \ll\frac{L(1+\log M)}{\ell}=o(1).
\end{equation*}
Thus \(R/\Phi(R)=(1+o(1))B\). Since \(\Phi(Rn)\le n\Phi(R)\),
the integer \(R\lfloor r/\Phi(R)\rfloor\) has \(\Phi\)-value at most
\(r\) and is at least \(rR/\Phi(R)-R\). This gives the lower bound.

For the nonzero classes at the primes \(p\le k\), take \(L=1\).
Then \(Q_{\U}(k)=Q(k)\) by the reduction at the start of this section.
Mertens' product formula and \(\log s\sim\log\log k\) now give
\(Q(k)\sim e^\gamma k\log\log k\).
\end{proof}

We next estimate how a small set meets the translates of a periodic
set \(V\) defined by excluding at most \(2L\) classes at each of
finitely many primes \(p>s\). We allow \(2L\) in order to treat two
translates at once. Let \(W\) be the product of these primes and
\(\theta=\dens V\). Expectations and norms of periodic functions
use uniform probability on a full period in each variable.
The error terms below are uniform in the sets and residue classes,
for fixed constants in the hypotheses.

\begin{lemma}\label{smooth}
Let \(m=\lfloor(\log k)^{1/4}\rfloor\) and let \(u\in\N\) satisfy \((u,W)=1\).
If \(\mu(E)=O(\Delta)\), the \(W\)-periodic function
\begin{equation*}
 g_{E,V}(x)=\theta^{-1}\mu_z\one_E(z)\one_V(x+z)
\end{equation*}
satisfies \(\|g_{E,V}\|_m\le\mu(E)+o(\Delta)\).
If \(X\subseteq b+u\Z\) and \(u\mu(X)\ge\exp(-O(\ell^4))\), then
\begin{equation}\label{average}
 \mu_x\one_X(x)g_{E,V}(x)\le\mu(X)(\mu(E)+o(\Delta)).
\end{equation}
Moreover \(g_{E,V}(x)\le\mu(E)+o(\Delta)\) outside a subset of \(X\)
of mass \(o(\mu(X))\).

For any \(X\subseteq\Z\) with \(\mu(X)\ge k^{-C}\), where \(C\) is fixed,
we have
\begin{equation}\label{mix}
 \mu(X\cap(V-t))=(1+o(1))\theta\mu(X)
\end{equation}
outside a set of \(t\in u\Z\) of relative mass \(o(1)\).
\end{lemma}

\begin{proof}
Both assertions depend on the same estimate for intersections of
translates of \(V\). For \(j=2,m\) put
\begin{equation*}
 \Gamma_j(z_1,\ldots,z_j)=\theta^{-j}\E_{x\bmod W}
                 \prod_{i=1}^j\one_V(x+z_i).
\end{equation*}
We claim that \(\|\Gamma_j\|_s\le1+o(1)\).
At a prime \(p\mid W\) let \(F\) be the set of \(e\le2L\) excluded
classes. Reveal the independent uniform shifts \(z_i\bmod p\) in order.
Let \(R_i\) count the elements of \(F-z_i\) already in
\(\bigcup_{l<i}(F-z_l)\). Conditionally on the previous shifts,
\(R_i\le e\) and the probability that \(R_i>0\) is at most
\((i-1)e^2/p\). Since \(je/p=o(1)\), the factor of \(\Gamma_j\) at \(p\)
satisfies
\begin{equation*}
 \frac{1-je/p+\sum_iR_i/p}{(1-e/p)^j}
 \le \exp\biggl(\frac2p\sum_iR_i\biggr).
\end{equation*}
Here \((1-e/p)^j\ge1-je/p\). Successive conditioning bounds the
\(s\)-th moment of this factor by
\begin{equation*}
 \prod_{i=1}^j\left(1+\frac{(i-1)e^2}{p}(\exp(2se/p)-1)\right)
 \le \exp\left(\frac{O(j^2sL^3\exp(4L))}{p^2}\right).
\end{equation*}
The moments multiply over the primes. Thus
\begin{equation*}
 \log\|\Gamma_j\|_s\ll j^2 L^3\exp(4L)\sum_{p>s}p^{-2}
 \ll \frac{j^2 L^3\exp(4L)}s=o(1)
\end{equation*}
since \(L=o(\ell)\) and \(j^2\le(\log k)^{1/2}\).

Expanding the \(m\)-th power and averaging over the finitely many
classes of \(x\) gives
\begin{align*}
 \E_x g_{E,V}(x)^m
 &=\mu_{z_1}\cdots\mu_{z_m}
       \left(\Gamma_m(z_1,\ldots,z_m)\prod_i\one_E(z_i)\right)\\
 &\le\|\Gamma_m\|_s\mu(E)^{m(1-1/s)}
\end{align*}
by H\"older's inequality. Taking roots proves the bound for the norm,
since \(\Delta^{-1/s}=1+o(1)\) and \(v^{1-1/s}=v+o(1)\) uniformly on
bounded nonnegative intervals. The norm is unchanged on conditioning
on \(b+u\Z\). A second application of H\"older's inequality on that class
costs a factor \((u\mu(X))^{-1/m}=1+o(1)\) in \eqref{average}.
For each fixed \(\varepsilon>0\), Markov's inequality bounds the relative
mass in \(X\) where \(g_{E,V}>\mu(E)+\varepsilon\Delta\) by
\begin{equation*}
 \frac{1}{u\mu(X)}
 \left(\frac{\mu(E)+o(\Delta)}{\mu(E)+\varepsilon\Delta}\right)^m=o(1).
\end{equation*}
As \(\ell^4=o(m)\), we may let \(\varepsilon\) tend to zero sufficiently
slowly.

Finally, \(\mu(X\cap(V-t))\) is periodic in \(t\). Its mean over \(u\Z\)
is \(\theta\mu(X)\), and its second moment is
\begin{equation*}
 \theta^2\mu_x\mu_y\one_X(x)\one_X(y)\Gamma_2(x,y)
 \le\theta^2\|\Gamma_2\|_s\mu(X)^{2-2/s}
 =(1+o(1))\theta^2\mu(X)^2.
\end{equation*}
The variance bound gives \eqref{mix}.
\end{proof}

For \(u\le k^{O(1)}\) let \(V_u\) be obtained from \(T\) by dropping
the restrictions at primes dividing \(u\). Then \(S\subseteq V_u\),
the period of \(V_u\) is coprime to \(u\), and
\(\dens V_u=(1+o(1))\tau\) by \eqref{tailq}.

\section{Cliques and residue classes}

Suppose that \(D\) meets every \(k\)-element subset of \(S\) and that
\(d_*(D)\le\beta/Q_{\U}(k)\). Choose \(\mu\) as in Lemma~\ref{mean}.
Put \(A=D\cup(-D)\cup\{0\}\), so that
\(\mu(A)=d_*(D)\le(\beta+o(1))\Delta\) by Lemma~\ref{size}.
Join distinct \(x,y\in S\) if \(y-x\in A\). Every independent set
has at most \(r\) elements. Choose a constant \(a\) with
\(4/5<a<2-\beta\). We shall use the inequalities
\begin{equation}\label{eq:constants}
 3a>2\beta,\qquad 3\beta-2a<2.
\end{equation}

Apply Lemma~\ref{smooth} with \(u=1\), \(E=A\), \(V=T\) and \(X=S\).
There is \(G\subseteq S\) of mass \((1-o(1))\sigma\) such that for \(x\in G\),
\begin{equation}\label{eq:degrees}
 \mu((x+A)\cap G)\le\tau g_{A,T}(x)
 \le (\beta+o(1))\tau\Delta=(\beta+o(1))\sigma/r.
\end{equation}
Choose a maximum independent set \(x_1,\ldots,x_n\) in \(G\), \(n\le r\).
Its closed neighbourhoods \(N_i\) in \(G\) cover \(G\). The sets
\(C_i=N_i\setminus\bigcup_{j\ne i}N_j\) are disjoint cliques. Indeed, two
nonadjacent vertices in \(C_i\) could replace \(x_i\) to give a larger
independent set. Counting the points
covered once and using \eqref{eq:degrees} gives
\begin{equation*}
 \sum_i\mu(C_i)\ge2\mu(G)-\sum_i\mu(N_i)\ge(2-\beta-o(1))\sigma.
\end{equation*}
Discard cliques of mass less than \(a\tau\Delta\). Since \(r\tau\Delta=\sigma\),
the remaining ones have total mass at least \((2-\beta-a-o(1))\sigma\).

To locate a residue class containing most of one clique, we count
pairs at a given distance in all the remaining cliques. A single
clique may have too little mass for \eqref{average} with \(u=1\).
Once we have found a residue class containing most of it, we can
apply the same argument within that class.

\begin{lemma}\label{lem:concentration}
Let \(u\in\N\), \(u\ll1/\Delta\), and \(J=u\Z\). Suppose finitely many disjoint cliques
\(C_i\subseteq S\cap(b+J)\) have masses \(m_i\ge(a-o(1))\tau\Delta\), with
\(u\sum_i m_i\ge\exp(-O(\ell^2))\). Put
\begin{equation*}
 R(h)=\sum_i\mu(C_i\cap(C_i-h)).
\end{equation*}
There is a symmetric set \(P\subseteq A\cap J\), containing zero, such that
\(H=P-P=q\Z\subseteq J\) is a subgroup and \(\mu(H)\asymp\Delta\). We have
\begin{align}
 uR(t)&\ge\exp(-O(\ell^4)) &&(t\in P),\label{eq:pop}\\
 \mu(P\cap(P-h))&\ge(2a-\beta-o(1))\Delta &&(h\in H).\label{eq:repr}
\end{align}
For some \(i\), a single class modulo \(q\) contains mass \((1-o(1))m_i\) of \(C_i\).
\end{lemma}
\begin{proof}
All errors are uniform in the shifts. The function \(R\) is even and vanishes off \(A\cap J\). Let
\(\rho_j=\exp(-j\ell^3)\) and
\(P_j=\{t:uR(t)\ge\rho_j\}\) for \(1\le j\le\lfloor\ell\rfloor+1\).
These nested symmetric sets contain zero, since \(uR(0)=u\sum_i m_i\ge\exp(-O(\ell^2))\).

For \(h\in P_j\) with \(j\le\lfloor\ell\rfloor\), write \(X_i=C_i\cap(C_i-h)\),
\(X=\bigcup_i X_i\), so that \(\mu(X)=R(h)\). Define
\begin{equation*}
 F_h(t)=\sum_i\mu_x\,\one_{X_i}(x)\one_{C_i}(x+t).
\end{equation*}
By \eqref{product},
\begin{equation}\label{eq:massF}
 \mu_t F_h(t)=\sum_i\mu(X_i)m_i\ge(a-o(1))\tau\Delta R(h).
\end{equation}
On the other hand, \(F_h(t)\le\min(R(t),R(t-h))\), using translation
by \(h\) in the second bound. Thus off
\(E=P_{j+1}\cap(h+P_{j+1})\) the contribution is at most
\(\rho_{j+1}\mu(A)/u=o(\tau\Delta R(h))\). Here
\(\rho_{j+1}/\rho_j=\exp(-\ell^3)=o(\tau)\).

On \(E\) use \(F_h(t)\le\mu_x\one_X(x)\one_{V_u}(x+t)\).
The factor \(\one_{V_u}(x+t)\) is a finite sum of products of residue class
indicators in \(x\) and \(t\). Hence we may average over \(t\) first in this
upper bound. By \eqref{average},
\begin{equation*}
 \mu_t\one_E(t) F_h(t)
 \le\dens(V_u)\,\mu_x\one_X(x)g_{E,V_u}(x)
 \le(1+o(1))\tau R(h)(\mu(E)+o(\Delta)).
\end{equation*}
Combining with \eqref{eq:massF} gives \(\mu(E)\ge(a-o(1))\Delta\).
Since every \(P_j\) has mass at most \(\mu(A)\), for some \(1\le j\le\lfloor\ell\rfloor\) the mass
of \(P_{j+1}\setminus P_j\) is \(o(\Delta)\). For \(P=P_j\) we have \eqref{eq:pop}
and, uniformly,
\begin{equation}\label{eq:P1}
 \mu(P\cap(P-t))\ge(a-o(1))\Delta\qquad (t\in P).
\end{equation}

The function \(\mu(P)-\mu(P\cap(P-t))\) is subadditive, being half the
mass of the symmetric difference. By \eqref{eq:P1}, if \(t\) is a sum of
\(m\) elements of \(P\), where \(m=2,3\), the intersection has mass at least
\((ma-(m-1)\beta-o(1))\Delta\). The bound for \(m=3\) is strictly positive
by \eqref{eq:constants}, so \(3P\subseteq P-P=2P\). Since \(0\in P=-P\),
we have \(4P\subseteq3P\subseteq2P\), so \(H=2P\) is a subgroup. The bound for \(m=2\) gives \eqref{eq:repr}.
We have \(\mu(H)\ge\mu(P)\ge(a-o(1))\Delta\) by \eqref{eq:P1}. Also
\begin{equation*}
 (2a-\beta-o(1))\Delta\mu(H)
 \le\mu_h\mu_x\one_P(x)\one_P(x+h)=\mu(P)^2=O(\Delta^2).
\end{equation*}
Thus \(H=q\Z\) with \(q\asymp1/\Delta\).

Finally put \(m_{i,b}=\mu(C_i\cap(b+H))\), \(b\bmod q\).
Separate the points \(x,x+t\) by their classes modulo \(q\) and apply
\eqref{product} to each pair of classes. This gives
\begin{equation*}
 \sum_i\left(m_i^2-\sum_b m_{i,b}^2\right)
 =\mu_t\one_{t\notin H}R(t)\le\rho_j\mu(A)/u
 =o\left(\sum_i m_i^2\right),
\end{equation*}
since \(\sum_i m_i^2\ge(a-o(1))\tau\Delta\sum_i m_i\).
For some \(i\) we therefore have \(\sum_b m_{i,b}^2\ge(1-o(1))m_i^2\).
The conclusion follows from \(\sum_b m_{i,b}^2\le m_i\max_b m_{i,b}\).
\end{proof}

We first apply Lemma~\ref{lem:concentration} with \(u=1\) and the retained
cliques. It gives a subgroup, now denoted \(J=u\Z\) with
\(u\asymp1/\Delta\), and a clique \(C\) obtained by intersecting one of these
cliques with a single class \(b+J\). In particular
\begin{equation*}
 (a-o(1))\tau\Delta\le\mu(C)\le(\beta+o(1))\tau\Delta.
\end{equation*}
Next apply the same lemma in \(b+J\) to the \emph{single} clique \(C\).
This is valid because \(u\mu(C)\gg\tau\ge\exp(-O(\ell^2))\).
We keep the sets \(P,H=q\Z\) for the remainder of the proof. In particular
\(R(t)=\mu(C\cap(C-t))\) in \eqref{eq:pop}.
A class modulo \(q\) contains mass \((1-o(1))\mu(C)\) of \(C\). Its mass
in \(S\) is \(\sigma/\Phi(q)\), so
\begin{equation}\label{eq:classsize}
 x:=\frac{r}{\Phi(q)}\ge a-o(1).
\end{equation}

\section{Almost all multiples}
We next show that the multiples outside \(A\) have negligible mass,
\begin{equation}\label{eq:almost}
 \mu(H\setminus A)=o(\Delta).
\end{equation}
Write \(V=V_u\), \(\theta=\dens(V)\sim\tau\) and
\(\xi=\mu(C)/(\theta\Delta)\), so \(a-o(1)\le\xi\le\beta+o(1)\).
For \(t\in P\) put \(X_t=C\cap(C-t)\), \(m_t=\mu(X_t)\) and \(V_t'=V\cap(V-t)\).
For any \(y\in X_t\), both \(y,y+t\) are in the clique. Thus
\(C\cup(C-t)\subseteq y+A\). Intersect with \(V_t'\) and average over
\(y\in X_t\). By \eqref{eq:pop} and \eqref{average} with \(E=A\) and
\(V_t'\) in place of \(V\) (at most \(2L\) exclusions per prime), we obtain
\begin{equation}\label{eq:double}
 \mu(C\cap(V-t))+\mu((C-t)\cap V)-m_t
 \le(\beta+o(1))\Delta\,\mu(V_t').
\end{equation}
Here we used \(C\subseteq V\). Apply \eqref{mix} over \(J\) to
\(X=C\) and \(X=V\). For \(\mu((C-t)\cap V)=\mu(C\cap(V+t))\) use \(-t\)
in place of \(t\). The exceptional set is periodic and thus has
the same mass after reflection.
Since \(\mu(J)\asymp\Delta\), substitution in \eqref{eq:double} gives,
outside a set of \(t\in P\) of mass \(o(\Delta)\),
\begin{equation}\label{eq:m}
 m_t\ge(2\xi-\beta-o(1))\theta^2\Delta.
\end{equation}

For \(t,v\in P\), inclusion and exclusion inside \(C\cap(V-t)\cap(V-v)\) give
\begin{align}
 \mu(C\cap(C-t)\cap(C-v))
 &\ge\mu(X_t\cap(V-v))+\mu(X_v\cap(V-t))\notag\\
 &\hspace{1em}-\mu(C\cap(V-t)\cap(V-v)).\label{eq:triple}
\end{align}
For fixed \(t\in P\), \(m_t\ge k^{-2}\) for large \(k\) by \eqref{eq:pop}.
Thus the first term on the right is \((1+o(1))\theta m_t\) except for
\(o(\Delta)\) mass of \(v\in J\), uniformly in \(t\). The second term is
\((1+o(1))\theta m_v\) with the same exception bound for fixed \(v\). For the last term, outside \(o(\Delta)\)
mass of \(t\in J\) we have \(\mu(C\cap(V-t))=(1+o(1))\xi\theta^2\Delta\).
Apply \eqref{mix} again to this intersection to get
\((1+o(1))\xi\theta^3\Delta\) outside \(o(\Delta)\) mass of \(v\in J\).

We need these estimates under the functional
\(\mathcal L(F)=\mu_h\mu_v F(v+h,v)\), with \(t=v+h\).
For a product \(F(t,v)=f(t)g(v)\) of simple functions, \eqref{product} gives
\(\mathcal L(F)=\mu(f)\mu(g)\). This agrees with either iterated mean
on every finite sum of such products. Each indicator of an exceptional set above, restricted to \(P\times P\), is of this form. For the first estimate in
\eqref{eq:triple} the exception depends on \(v\) only through its residue modulo the
period of \(V\), apart from \(\one_P(v)\). For the second, reverse the roles.
For the last, the dependence on both variables before restriction is
periodic. Splitting into these finitely many residue classes proves the
claim. Each exception therefore has \(\mathcal L\)-mass \(o(\Delta^2)\), by
using the order in which the corresponding estimate was proved. Their union has the same
bound.

For \((t,v)\in P\times P\) off this union, \eqref{eq:m} and \eqref{eq:triple} yield
\begin{equation*}
 \mu(C\cap(C-t)\cap(C-v))
 \ge(3\xi-2\beta-o(1))\theta^3\Delta>0.
\end{equation*}
The strict inequality follows from \eqref{eq:constants}. Taking \(y\)
in the triple intersection gives \(y+t,y+v\in C\) and hence
\(h=t-v\in A\). But for each \(h\in H\setminus A\), the
mass of \(v\) with \(v,v+h\in P\) is at least \((2a-\beta-o(1))\Delta\) by
\eqref{eq:repr}. Hence
\((2a-\beta-o(1))\Delta\,\mu(H\setminus A)\le o(\Delta^2)\), proving
\eqref{eq:almost}.

\section{Completion of the rigidity argument}
To pass from \eqref{eq:almost} to the inclusion \(q\N\subseteq D\),
we compare the mass outside \(H\) with the cost of choosing two
points at a prescribed distance. Put
\begin{equation*}
 e=\frac{1}{q\Delta},\qquad F=A\setminus H,\qquad f=\frac{\mu(F)}{\Delta},
 \qquad z=\prod_{\substack{p\in\PP,\ p\le s\\p\nmid q}}(1-d_p/p).
\end{equation*}
By \eqref{eq:almost}, \eqref{tailq} and \eqref{eq:classsize},
\begin{equation}\label{eq:parameters}
 e+f\le\beta+o(1),\qquad x=ez+o(1)\ge a-o(1),\qquad z\le1.
\end{equation}
In particular \(a-o(1)\le e\le\beta+o(1)\) and
\(z\ge a/e-o(1)>2/3\) for large \(k\).

Suppose \(t\in q\N\setminus D\). Let \(S'=S\cap(S-t)\), and
\(T'=T\cap(T-t)\). Put \(\sigma'=\dens(S')\) and
\(\tau'=\dens(T')\). At primes dividing \(q\) the restrictions do
not change. In the product of the small residue groups with \(p\nmid q\),
the two allowed sets have density \(z\) each, so their intersection has
density at least \(2z-1\). The small primes dividing \(q\) contribute
\(1/(Bz)\). Thus
\begin{equation}\label{eq:pairsieve}
 \sigma'\ge\frac{2z-1}{Bz}\tau',\qquad
 \log(1/\sigma')=O(\ell^2).
\end{equation}
For the last bound use at most \(2L\) exclusions at each large prime.
Each represented class modulo \(q\) has relative mass \(1/\Phi(q)\) in \(S'\).

Join distinct points of \(S'\) if their difference belongs to
\begin{equation*}
 A'=H\cup E,\qquad E=F\cup(F+t)\cup(F-t).
\end{equation*}
The independence number of this graph is at most \(r/2\). In fact, an independent set
of starts together with its translate by \(t\) gives twice as many distinct
points of \(S\) independent for \(A\). The difference within each pair is missing,
and a collision or a difference in \(A\) between pairs forces a difference
of starts in \(A'\).

Apply Lemma~\ref{smooth} with \(u=1\), \(V=T'\), \(X=S'\) and \(\mu(E)\le3f\Delta\).
By \eqref{eq:pairsieve}, for all starts outside a set of mass
\(o(\sigma')\) the relative mass of the closed neighbourhood in \(S'\)
is at most
\begin{equation*}
 \frac{1}{\Phi(q)}+\frac{\tau'}{\sigma'}(3f+o(1))\Delta
 \le\frac{1}{r}\left(x+\frac{3fz}{2z-1}+o(1)\right).
\end{equation*}
The closed neighbourhoods of a maximum independent set among the good
starts cover those starts. By \eqref{eq:parameters},
\begin{equation*}
 (\beta-ez)(2z-1)-(\beta-e)z=(1-z)(2ez-\beta)\ge0.
\end{equation*}
Consequently
\begin{equation*}
 2\le x+\frac{3fz}{2z-1}+o(1)\le3\beta-2x+o(1)
 \le3\beta-2a+o(1),
\end{equation*}
contrary to \eqref{eq:constants}. This proves \(q\N\subseteq D\).

It remains to show that \(\Phi(q)<k\). We shall use the following
form of the independent transversal argument of Haxell~\cite{Haxell}
and Aharoni, Berger and Ziv~\cite{ABZ}. We give the argument of
King~\cite{King} for finitely many parts whose vertex sets
may be infinite.

\begin{lemma}\label{lem:transversal}
Suppose a graph is partitioned into finitely many nonempty parts and
has edges only across parts. Let \(d\ge0\) and let \(\lambda\) be a nonnegative finitely
additive measure on its vertex subsets. If each part has mass greater than \(2d\)
and each open neighbourhood has mass at most \(d\), then there is an independent
set containing one vertex of every part.
\end{lemma}
\begin{proof}
Suppose a minimal subcollection with no such transversal has parts
\(W_1,\ldots,W_n\). There is an independent transversal of the first \(n-1\)
parts. We construct vertices \(x_i\) and disjoint nonempty sets \(Y_i\).
At each stage all the \(Y_i\) chosen so far lie in a common independent
transversal of the first \(n-1\) parts.

At stage \(i\) let \(X=\{x_j:j<i\}\) and \(Y=\bigcup_{j<i}Y_j\).
Write \(N(x)\) for the open neighbourhood of \(x\). The parts
met by \(Y\) together with \(W_n\) have total mass \(>2d(|Y|+1)\), since
\(Y\) is a partial transversal of the first \(n-1\) parts. The neighbourhoods
of \(X\cup Y\) have total mass at most \(2d|Y|\), as \(|X|\le|Y|\).
Choose \(x_i\) in those parts with no neighbour in \(X\cup Y\).
Among independent transversals \(R\) of the first \(n-1\) parts satisfying
\(R\cap N(x_j)=Y_j\) for \(j<i\), minimize \(|R\cap N(x_i)|\) and call this
intersection \(Y_i\). Previous choices ensure the feasible family is
nonempty, and \(Y_i\) is disjoint from \(Y\).

If \(Y_i\) is empty and \(x_i\in W_n\), we have a full transversal.
Otherwise, if \(Y_i\) is empty, replace the representative \(y\) of the part
of \(x_i\) by \(x_i\) in \(R\). Here \(y\in Y_j\) for a unique \(j<i\).
This preserves independence and all constraints before stage \(j\), but
decreases \(|R\cap N(x_j)|\), contrary to its minimality at that stage.
Thus each stage adds a nonempty \(Y_i\), impossible since their union
always has size at most \(n-1\).
\end{proof}

\begin{proof}[Completion of the proof of Proposition~\ref{sieve}]
Suppose \(\Phi(q)\ge k\). Choose \(k\) different classes represented in \(S\).
For each such class let \(X\) be its intersection with \(S\). Then
\(q\mu(X)=q\sigma/\Phi(q)\ge\sigma\). Apply Lemma~\ref{smooth} with
\(V=V_q\) and \(E=F\) separately on each \(X\). Uniformly in the class,
we can retain a subset of mass \((1-o(1))\sigma/\Phi(q)\) such that every
retained vertex \(y\) satisfies
\begin{equation*}
 \frac{\mu((y+F)\cap S)}{\sigma}
 \le\frac{\dens(V_q)}{\sigma}(f+o(1))\Delta
 =\frac{f+o(1)}{r}.
\end{equation*}
Use these retained parts, deleting the edges within each part. Across parts all
edges come from \(F\). By \eqref{eq:parameters},
\begin{equation*}
 x-2f\ge 3a-2\beta-o(1)>0.
\end{equation*}
For the measure \(\mu/\sigma\) each retained part has mass
\((x+o(1))/r\), more than twice the bound for the neighbourhoods. Lemma~\ref{lem:transversal} gives \(k\) independent
vertices in \(S\), a contradiction. We conclude \(\Phi(q)<k\).

Finally \(q\N\subseteq D\) gives \(Q_{\U}(k)/\beta\le q\le Q_{\U}(k)\).
Two distinct eligible moduli whose multiples are contained in \(D\) would
both lie in this interval, so neither could divide the other. Their least
common multiple is then at least twice either one, and the union of their
positive multiples has density at least \(3/(2Q_{\U}(k))\), too large.
This proves uniqueness.

Conversely, if \(\Phi(q)<k\), two members of any \(k\)-element subset
of \(S\) are congruent modulo \(q\). Hence \(q\N\) meets every
such subset. Taking \(q=Q_{\U}(k)\) gives the minimum, since the
inclusion just proved rules out any smaller density.
\end{proof}

\begin{proof}[Proof of Theorem~\ref{rigid}]
The reduction in Section~2 and Proposition~\ref{sieve} give
the positive assertion.

To see that the factor \(6/5\) is sharp, let \(M\) be the product of
the first \(l\ge3\) primes and put
\(k=2\varphi(M)+1\). We have \(\varphi(2M)=2\varphi(M)\).
If \(\varphi(n)<k\), then \(n\) has at most \(l\) distinct prime
divisors, since the product of the first \(l+1\) factors \(p-1\)
exceeds \(2\varphi(M)\). Hence \(n/\varphi(n)\le M/\varphi(M)\)
and \(Q(k)=2M\). Take
\begin{equation*}
 D=\{n\in\N:n\equiv 0,\pm M\pmod{5M}\}.
\end{equation*}
Translate any admissible \(k\)-tuple into the units modulo \(M\).
Three elements lie in the same class, say \(b+Mj_i\) for \(1\le i\le3\).
Two of the \(j_i\) are equal or adjacent modulo \(5\). Thus \(D\in\D_k\)
and \(d_*(D)=3/(5M)=6/(5Q(k))\). Yet the only element of \(D\)
up to \(2M\) is \(M\), and \(2M\notin D\). Thus no \(q\le Q(k)\) has \(q\N\subseteq D\).
\end{proof}

\begin{proof}[Proof of Corollary~\ref{successive}]
Since \(1<Q_i/Q_j\le1/\alpha<2\) for \(i<j\), the set \(Q_j\N\)
satisfies all the exclusions. Conversely, suppose that \(D\in\D_k\)
satisfies them and \(d_*(D)\le1/Q_j\). As \(1/Q_j\le1/(\alpha Q_1)\),
Theorem~\ref{rigid} with \(\beta=1/\alpha<6/5\) gives \(Q_i\N\subseteq D\)
for some \(i\). Then \(1/Q_i\le d_*(D)\le1/Q_j\), so \(i\le j\).
The exclusions force \(i=j\). The same argument works for the
other two densities because \(d_*\le\underline d\le d_2\)
and all three densities of \(Q_j\N\) equal \(1/Q_j\).
\end{proof}

\section{The minimum for every tuple size}

Corollary~\ref{successive} with \(j=1\) gives the minimum for all
sufficiently large \(k\). To make the threshold explicit we use the
spectral estimates in the electronic supplement listed under Data availability.

\begin{proof}[Proof of Theorem~\ref{main}]
Since \(Q(k)\N\in\D_k\) has all three densities
equal to \(1/Q(k)\) and \(d_*\le\underline d\le d_2\), we need
only prove \(d_*(D)\ge1/Q(k)\) for \(D\in\D_k\). We may discard
the odd elements of \(D\), since every admissible set lies in a single
class modulo \(2\).

First suppose \(k\ge2\,211\,841\) and \(d_*(D)\le1/Q(k)\).
Put \(r=k-1\), let \(W\) be the product of the primes up to \(4Q(k)+k\),
and take \(\mu\) as in Lemma~\ref{mean}. On the integers coprime to
\(W\), the mean relative degree of the difference graph is given by
the binary weight of Granville et al.~\cite[Section~3]{GKKLO},
\begin{equation*}
 P=\mu(\one_D w_W),\qquad
 w_W(h)=\prod_{p\mid W}\frac{p(p-2+\one_{p\mid h})}{(p-1)^2}.
\end{equation*}
Indeed, \(p-2+\one_{p\mid h}\) classes \(x\bmod p\) have both
\(x\) and \(x+h\) nonzero. The closed neighbourhoods of a maximum
independent set cover the vertices, so \(\mu(D)>0\).
Proposition~A.1 of \emph{Finite bounds for differences in admissible
tuples} in the supplement gives a clique of relative mass greater
than any prescribed \(b<2/r-P\).

Extend \(\mu\) to complex functions by linearity. The moment bounds
for \(w_W\) and the spectral estimate in the supplement give a clique
\(C\) for which the characters \(\chi\) of \(\Z\) satisfying
\(|\mu(\one_C\chi)|\ge0.59\,\mu(C)\) form a finite group.
Let \(q\) be its order and put \(m=\mu(D\cap q\Z)/\mu(D)\).
Combining the spectral estimate with the overlap bound in
Proposition~B.3 of the same note gives, for \(c=0.348101\),
\begin{equation*}
 0.755<c m+(1-c)q\mu(D)m^2\le m.
\end{equation*}
The last inequality uses \(q\mu(D)m\le1\). Since \(m\le1\) and
\(\mu(D)\le1/Q(k)\), we obtain \(q/Q(k)>(0.755-c)/(1-c)>1/2\).
If \(\varphi(q)\ge k\), the
estimate for independent representatives in the supplement
gives \(k\) points
coprime to \(W\) in distinct classes modulo \(q\) with all differences
outside \(D\), contradicting \(D\in\D_k\).

Thus \(\varphi(q)\le r\) and \(q\le Q(k)\). Also \(2\varphi(q)>r\),
since otherwise \(\varphi(2q)\le r\) despite \(2q>Q(k)\).
In this range the supplement gives bounds of the form
\(1-m<\lambda(q/Q(k))^2\), with \(\lambda\le0.159\). The choice of
\(\lambda\) depends in part on which of \(3\) and \(5\) divide \(q\).
If \(t\in q\N\setminus D\), the resulting estimate for pairs gives \(\lfloor r/2\rfloor+1\) disjoint pairs \(x,x+t\) of integers
coprime to \(W\) whose union avoids \(D\). This union contains an
admissible \(k\)-tuple, again a contradiction. Hence \(q\N\subseteq D\)
and \(1/q\le d_*(D)\le1/Q(k)\), so \(q=Q(k)\).

Finally, \(\D_k\subseteq\D_l\) for \(k\le l\), since every subset
of an admissible set is admissible. On each interval of constant
\(Q\) it therefore suffices to prove the lower bound at the right
endpoint. A computation gives a partition of \(2\le k\le2\,211\,840\)
into \(239\) such intervals, treating \(k=32\) separately from
\(25\le k\le31\). The constructions for \(l\le40\) and the
clique and residue class estimates for \(l\ge41\) in the supplement
give \(d_*(D)\ge1/Q(l)\) for every \(D\in\D_l\) at each right
endpoint \(l\). This completes the proof.
\end{proof}

\section{Differences between four parts}

By Polymath~\cite[Theorem~16(i)]{Polymath}, \(\mathcal K\in\D_{50}\).
To use Merikoski's sieve we consider differences across a prescribed
partition of an admissible tuple.

For \(b\ge1\) let \(\mathcal B_b\) consist of the sets \(D\subseteq\N\)
such that for every admissible set of \(4b\) integers and every partition
of this set into four parts of size \(b\), there are two elements in
different parts whose absolute difference belongs to \(D\).
For two equal parts, the analogous condition implies that \(D\) has full
asymptotic density among the even integers (see Benatar~\cite[Lemma~3.1]{Benatar}).

\begin{lemma}\label{blocks}
For every positive integer \(b\),
\begin{equation*}
 \min_{D\in\mathcal B_b}d_*(D)=\frac16.
\end{equation*}
\end{lemma}

\begin{proof}
Fix \(D\in\mathcal B_b\). For an interval \(I\) write \(D_a(I)=\#\{n\in D\cap I:n\equiv a\bmod 6\}\).
If \(d_*(D)<1/6\), then for some fixed \(0<\eta<1\) and
\(a\in\{2,4\}\) there are arbitrarily long intervals \(I=(u,u+L]\),
\(u\ge0\), with
\begin{equation*}
 D_0(I)+2D_a(I)\le(1-\eta)L/6.
\end{equation*}
This follows by taking the less frequent of the two classes in
each interval with \(|D\cap I|\le(1-\eta)L/6\) and passing to a subsequence.

Choose four such intervals \(I_j=(u_j,u_j+L_j]\) successively.
Put \(M_0=0\), \(M_j=u_j+L_j\), and let \(V_j\) consist of the integers
in \((u_j+M_{j-1},M_j]\) congruent to \(0,0,a,a\pmod 6\), respectively.
We can make all four sets arbitrarily large with
\(|V_j|\ge(1-\eta/2)L_j/6\). For \(i<j\), \(x_i\in V_i\) and \(x_j\in V_j\)
we have \(x_j-x_i\in I_j\). Choose one point independently and uniformly
from each set. At steps \(2,3,4\), the numbers of choices creating a
difference in \(D\) with an earlier point are at most
\begin{equation*}
 D_0(I_2),\qquad 2D_a(I_3),\qquad 2D_a(I_4)+D_0(I_4),
\end{equation*}
respectively. Thus the proportion of quadruples avoiding \(D\) is at
least \(\rho=(\eta/2)^3\).

Let \(B=\prod_{5\le p\le4b}p\), over primes, and set \(s=bB\).
Draw \(s\) points independently with replacement from each \(V_j\).
The probability that every quadruple with one point from each part
avoids \(D\) is at least \(\rho^{s^4}\). To see this, replace one
coordinate at a time by \(s\) independent copies. Conditional on
the other coordinates, a success probability \(z\) becomes \(z^s\),
where success requires all the quadruples formed so far to avoid
\(D\). Apply \(\E z^s\ge(\E z)^s\) at each of the four steps. The probability of a repetition within
any part is at most \(4\binom{s}{2}/\min_j|V_j|\), which we may take
smaller than \(\rho^{s^4}\).
We can therefore retain \(b\) distinct points of one residue class
modulo \(B\) in each part, with every difference between distinct parts outside \(D\).
Their union occupies at most one class modulo \(2\), two modulo \(3\)
and four modulo each prime \(5\le p\le4b\). It is admissible, a
contradiction. Conversely, \(6\N\) belongs to \(\mathcal B_b\), since
four representatives, one from each part, occupy at most two classes
modulo \(6\) by admissibility at \(2\) and \(3\).
\end{proof}

To obtain consecutive primes we use the congruence argument of
Banks, Freiberg and Turnage-Butterbaugh~\cite{BFTB} and
Pan~\cite{Pan}, in the form used by Merikoski~\cite[Section~5]{Merikoski}.

\begin{proof}[Proof of Theorem~\ref{gaps}]
Fix a sufficiently large multiple \(K=4b\) of \(400\), an admissible
set of \(K\) shifts and a partition into four parts of size \(b\).
Translate the shifts to have minimum \(0\) and maximum \(H\).
For fixed sufficiently small \(\varepsilon>0\) and all sufficiently large
\(N\), the modulus \(W\) in Merikoski~\cite[(2.1), Proposition~18]{Merikoski}
is the product of the primes up to \(\varepsilon\log N\) with at most one exception.
For \(N\) large enough we can choose distinct prime factors
\(p_t>H\) of \(W\), one for each omitted integer \(t\in[0,H]\).
Impose \(n\equiv-t\pmod{p_t}\) for every such \(t\).
For every selected shift \(h\) we have
\(0<|h-t|\le H<p_t\), so \(p_t\nmid n+h\). Complete the class
\(c_N\bmod W\) by admissibility at the other prime factors of \(W\).
The shifts lie in \([0,N]\), and all shift differences have prime
factors at most \(H\le\varepsilon\log N\).

By Merikoski~\cite[Proposition~18]{Merikoski}, there is an
\(n\in[N,2N]\) in this class such that at least two of the four parts
contain shifts giving primes. Since \(p_t\le\varepsilon\log N<n+t\), each omitted
position \(n+t\) is composite. In the increasing list of primes in \([n,n+H]\), two successive
primes must therefore belong to different parts. Taking \(N=3^j\) for successive sufficiently large integers \(j\)
gives disjoint intervals. Hence one of
the finitely many differences between distinct
parts occurs infinitely often as a consecutive prime gap. This proves
\(\mathcal G\in\mathcal B_b\). Lemma~\ref{blocks} and the inclusion
\(\mathcal G\subseteq\mathcal K\) give the result.
\end{proof}

\section*{Data availability}
\url{https://github.com/mathma-code/admissible-tuples-difference-density}

\newpage
\section*{Use of artificial intelligence}
AI tools were used to develop and check proofs, write and run
verification programs, and draft and revise the manuscript.
The authors take full responsibility for the content of this paper.

\begingroup
\small
\setlength{\bibsep}{0.15em plus 0.3pt}

\endgroup

\end{document}